\documentclass[10pt,a4paper]{article}
\usepackage{amsmath}
\usepackage{amssymb}
\usepackage{amsthm}
\usepackage{hyperref}
\usepackage{mathrsfs}
\usepackage{natbib}
\usepackage{color}
\usepackage{authblk}
\usepackage{orcidlink}
\title{Chebyshev direction of closed convex pointed cones}
\author[1]{Manu Mathew\,\orcidlink{0009-0005-2336-7141} \thanks{Email address: 314manumathew@gmail.com}}
\author[2]{A. Chandrashekaran\,\orcidlink{0000-0002-7015-2005} \thanks{Email address: chandru1782@gmail.com}}
\affil[1,2]{Department of Mathematics (DST-FIST Supported),  \authorcr Central University of Tamil Nadu \authorcr Thiruvarur, India}
\begin{document}
	\date{}
	\maketitle
	\newtheorem{thm}{Theorem}
	\newtheorem{lem}{Lemma}
	\newtheorem{defn}{Definition}
	\newtheorem{prop}{Proposition}
	\newtheorem{col}{Corollary}
	\theoremstyle{definition}
	\newtheorem{ex}{Example}
	\theoremstyle{definition}
	\newtheorem{rmk}{Remark}
	\begin{abstract}
		In this paper, we extend the concepts of the Chebyshev center and Chebyshev radius of a bounded set to the Chebyshev direction and Chebyshev angle of a closed, convex, pointed cone, and prove their existence and uniqueness. Furthermore, we formulate the problem of finding the Chebyshev direction as a max-min optimization problem and solve it for polyhedral cones. Finally, we demonstrate two key applications of our framework: using the Chebyshev direction to determine whether a doubly nonnegative matrix is completely positive; and using the associated Chebyshev angle to quantify the index/measure of pointedness of a polyhedral cone.
	\end{abstract}

\section{Introduction}
\par A classical problem in computational geometry is to find the circle of minimal radius that encloses a finite set of points in the Euclidean plane $\mathbb{R}^{2}$, a problem originally posed by Sylvester in \cite{sylvester_1857}. This formulation naturally generalizes to higher dimensions. Let $A$ be a finite subset of the $n$-dimensional Euclidean space $\mathbb{R}^{n}$. The objective is to determine a closed ball of minimal radius that contains $A$. We formally refer to this unique optimal ball as the smallest enclosing ball ($\mbox{SEB}(A)$) of the set $A$. While the existence and uniqueness of $\text{SEB}(A)$ are well-established foundational results, the exact computation of the ball can be formulated as a second-order optimization problem. Various efficient approximation algorithms have been widely developed to solve real-world problems involving $\text{SEB}(A)$. For a comprehensive analysis of the smallest enclosing ball $\mbox{SEB}(A)$ and its corresponding algorithmic formulations, the reader is referred to \cite[Section 2]{Nielsen_2004}.

\par This formulation extends naturally to an arbitrary metric space $(M, d)$ by considering a bounded subset $A \subseteq M$, where the objective is to find the closed ball with the smallest radius that completely encloses $A$. The center of this optimal ball is formally known as the Chebyshev center of $A$. Although the concept is structurally well-defined, the existence and uniqueness of this center are not inherently guaranteed in general metric spaces. In finite-dimensional Banach spaces, existence is ensured by a standard compactness argument, though uniqueness may still fail. Within the framework of Hilbert spaces, both existence and uniqueness are fully guaranteed (see Theorem 4.12 and Theorem 5.5 of \cite{Alimov_2019}).

\par In this paper, we extend the concept of the Chebyshev center to a closed convex cone $K \subseteq \mathbb{R}^n$. Since any non-trivial cone is inherently unbounded, the classical definition of a Chebyshev center in a finite-dimensional Hilbert space is not directly applicable. We start from Theorem 1 of \cite{Manu_2027}.

\begin{thm}\cite[Theorem 1]{Manu_2027}\label{Suff_completely_positive1}
	A positive semidefinite matrix $M\in M_n(\mathbb{R})$ with $M=AA^T$ for some $A\in M_{n\times m}(\mathbb{R})$ is completely positive if there exists a unit vector $v\in \mathbb{R}^m$ such that $\bar{A}(v)\geq \sqrt{\frac{m-1}{m}}e$. Here, $\bar{A}$ is the matrix whose row vectors are those of $A$ normalized. 
\end{thm}
The geometric idea in the proof of the above theorem is to rotate all the row vectors of the matrix $A$ to the nonnegative orthant using an orthogonal matrix and consider the resultant nonnegative vectors to arrive at a nonnegative factorization to establish complete positivity of the matrix $M$. We achieve this by enclosing the pointed cone generated by the row vectors of the matrix $A$ inside a circular cone and rotating the center of this cone appropriately to move the circular cone completely inside the nonnegative orthant. This ensures that all the row vectors of the matrix $A$ are also moved inside the nonnegative orthant whenever possible, so that it establishes the complete positivity of $M$. A choice of the unit vector $v$ in Theorem \ref{Suff_completely_positive1} is the center of the minimal-angle circular cone that encloses the polyhedral cone generated by the row vectors of the matrix $A$. 

The problem of enclosing a pointed cone inside a circular cone is very much similar to the smallest enclosing ball of a bounded set. We define the central direction of this minimal circular cone as the Chebyshev direction of $K$ and its angle as the Chebyshev angle. Since the minimal-angle circular cone enclosing a non-pointed cone reduces to a half-space, we restrict our subsequent analysis to the class of pointed cones. Motivated by this, we study minimal circular cones that contain a given closed, convex, pointed cone. We observe that the Chebyshev direction defined herein coincides with the direction of the Chebyshev center of $K \cap \mathbb{S}$, where $\mathbb{S}$ is the set of unit vectors in $\mathbb{R}^n$, evaluated with respect to the angular distance or arc length. This equivalence validates our naming convention.

\par In this work, we establish the existence and uniqueness of the newly defined Chebyshev direction and Chebyshev direction of a closed convex pointed cone $K$. We formulate the corresponding optimization problem as a max-min program and present a solution method for the case where $K$ is a pointed polyhedral cone. As a practical application, we demonstrate that this Chebyshev direction can be utilized to identify the optimal vector satisfying the sufficient conditions for a doubly nonnegative matrix to be completely positive, expanding upon the framework established in our previous work \cite{Manu_2027}.

	\section{Notations}
	Let $V$ be a finite-dimensional real inner product space. A subset $K$ of $V$ is a cone if $\alpha x\in K$ for all $\alpha\geq 0$ and a convex cone if $\alpha x+\beta y \in K$ for all $x,y\in K$ and $\alpha,\beta \geq0$. The cone $K$ is closed if it is topologically closed and pointed if $K\cap (-K)=\{0\}$. A pointed closed convex cone $K$ is a proper cone if the interior of $K$ is non-empty. Therefore, every proper cone $K$ contains a basis of $V$. The dual of a cone $K$ is defined as 
	$K^*:=\{x\in V\ |\ \langle x,y \rangle \geq 0\ \forall \ y\in K \}$. We say $K$ is sub-dual if $K\subseteq K^*$ and self-dual if $K=K^*$.
	\par We work with $n$ dimensional real inner product space $\mathbb{R}^n$ with usual inner product. Given non-zero vectors $u,v\in \mathbb{R}^n$, the angle between $u$ and $v$ is defined as $\theta(u,v):=\arccos\left( \frac{\langle u,v \rangle}{\|u\|\|v\|}\right)$. We use the notation $c(u,v)$ to denote $\cos(\theta(u,v))$. The unit vector in the direction of a non-zero vector $u\in \mathbb{R}^n$ is denoted by $\bar{u}$. We denote by $\mathbb{S}$ the unit sphere in $\mathbb{R}^n$; here $n$  is contextually determined by the ambient Euclidean space. The set $\{1,2,\dots,n\}$ is denoted by $\langle n \rangle$.
	\par For $\emptyset\neq G\subseteq\mathbb{R}^n$, convex hull of $G$ is denoted by $\mbox{conv}(G)$. The convex cone  generated by $G$ is defined as
	$$\mbox{cone}(G):=\left\{\sum_{i=1}^m \alpha_i g_i\ |\ g_i\in G,\ \alpha_i\geq 0 \ \mbox{and} \ m\in \mathbb{N} \right\}.$$
	A cone $K$ in $\mathbb{R}^n$ is a polyhedral cone if there exists a finite set $G$ of $\mathbb{R}^n$ such that $K=\mbox{cone}(G)$. For a closed convex pointed cone $K$ in $\mathbb{R}^n$, $G(K)$ denotes a closed set of unit vectors such that $K=\mbox{cone}(G(K))$. Note that $G(K)$ exists for all closed cones $K$ and it need not be unique. A subset $B \subseteq K$ is said to be a base of $K$ if $0 \notin B$ and each $k \in K \setminus \{0\}$ admits a unique representation $k = \lambda b$ with $\lambda > 0$ and $b \in B$.	
	\par Now, let us define circular cones in $\mathbb{R}^n$ with central direction $u$ and angular radius $\phi$.
	
	\begin{defn}
		For a unit vector $u\in \mathbb{R}^n$, the circular cone with central direction $u$ and angular radius $\phi\in [0,\frac{\pi}{2}]$ is defined as
		$$C(u,\phi):=\{x\in \mathbb{R}^n\ |\ \langle x,u \rangle \geq \|x\| \cos \phi\}.$$
	\end{defn}
	Note that for $x\in \mathbb{R}^n$ and $u\in \mathbb{S}$, we have $\langle x,u \rangle \geq \|x\| \cos \phi$ if and only if $c(x,u)\geq \cos \phi$ if and only if $\theta(x,u)\leq \phi$. Therefore $C(u,\phi)$ is the collection of all vectors in $\mathbb{R}^n$ that make an angle less than or equal to $\phi$ with $u$.
	
	\section{Minimal-angle circular cone}
		\par This section is dedicated to establishing some useful geometric properties and results about circular cones that enclose a given closed, convex, pointed cone. The central result of this discussion is that, for any given closed convex pointed cone $K$, there exists a unique circular cone of minimum angle that contains $K$.
	\par The following lemma guarantees the existence of an orthogonal map between two sets of $m$ linearly independent vectors having the same inner product structure, which will be essential for our subsequent analysis:
	\begin{lem}\label{orthogonal_map-existance}
		Let $\{u_1,u_2,\dots, u_m\}$ and $\{v_1,v_2,\dots, v_m\}$ be two sets of $m$ linearly independent vectors in $\mathbb{R}^n$. If $\langle u_i,u_j \rangle =\langle v_i,v_j \rangle$ for all $i,j\in \langle m \rangle$, there exists an orthogonal transformation $O:\mathbb{R}^n \rightarrow \mathbb{R}^n$ such that $O(u_i)=v_i$ for all $i\in \langle m \rangle$.
	\end{lem}
	\begin{proof}
		Let $U:=\mbox{Span}\left(\{u_1,u_2,\dots, u_m\}\right)$ and $V=\mbox{Span}\left(\{v_1,v_2,\dots, v_m\}\right)$. We have $\mathbb{R}^n=U\oplus U^{\perp}=V\oplus V^{\perp}$. Consider orthonormal bases $\{u_{m+1}', u_{m+2}', \dots, u_{n}'\}$ of $U^{\perp}$ and $\{v_{m+1}', v_{m+2}', \dots, v_{n}'\}$ of $V^{\perp}$.
		\par Now, both $U'=\{u_1,u_2,\dots, u_m,u_{m+1}', u_{m+2}',\dots, u_{n}'\}$ and\\ $V'=\{v_1,v_2,\dots, v_m,v_{m+1}', v_{m+2}',\dots, v_{n}'\}$ are bases for $\mathbb{R}^n$. Consider linear operator $O$ on $\mathbb{R}^n$ defined as $O(u_i)=v_i$ for all $i\in \langle m \rangle$ and $O(u_i')=v_i'$ for all $i\in \langle n \rangle \setminus \langle m \rangle$. As $O$ preserves the inner product on the basis $U'$, it is easy to see that $O$ preserves the inner product on $\mathbb{R}^n$. Hence $O$  is an orthogonal transformation on $\mathbb{R}^n$ such that $O(u_i)=v_i$ for all $i\in \langle m \rangle$.
	\end{proof}
	
	\par For $x,y\in \mathbb{S}$, $\theta(x,y)$ defines a metric on $\mathbb{S}$. The only difficulty in proving that $\theta$ is a metric is to establish the triangle inequality, which is guaranteed by Proposition 2.1 of \cite{Bridson_1999}. We refer to $\theta$ as the angular distance metric on $\mathbb{S}$. Note that, when angles are measured in radians, the angular distance $\theta(x,y)$ between any two points $x,y \in \mathbb{S}$ coincides precisely with their arc length, which corresponds to the geodesic distance on the unit sphere.
	 
	\par The following lemma establishes the equivalence between angular distance and the Euclidean distance on $\mathbb{S}$.
	
	\begin{lem}\label{equvalance_of_angle_metric_with_Euclidian_metric}
		For all $x, y \in \mathbb{S}$, we have $\frac{2}{\pi}\theta(x,y) \leq \|x - y\|_2 \leq \theta(x,y)$. In other words, on $\mathbb{S}$, the angular distance metric and the Euclidean metric are equivalent.
	\end{lem}
	\begin{proof}
For all $x,y\in \mathbb{S}$, we have 
		\begin{equation}\label{norm square}
			\displaystyle\left(\|x-y\|_2\right)^2=\langle x-y, x-y \rangle=2-2\cos(\theta(x,y)).
		\end{equation}
\noindent For the first inequality, consider 
		$$f\left(\theta(x,y)\right):=2-2\cos (\theta(x,y))-\dfrac{4}{\pi^2}(\theta(x,y))^2.$$
		Let $t:=\theta(x,y)$. Note that $t\in [0,\pi]$. We have $f(t)=2-2\cos t-\dfrac{4}{\pi^2}t^2$. Now, by using the second derivative test, we conclude that $f(t)\geq 0$ for all $t\in [0,\pi]$. So, we have $\dfrac{4}{\pi^2}\theta(x,y)^2\leq 2-2\cos(\theta(x,y))$ and from equation (\ref{norm square}), we conclude that $\frac{2}{\pi}\theta(x,y)\leq \|x-y\|_2$.
		\par To get the second inequality, we proceed in the same way. Consider the function $g(\theta(x,y)):=(\theta(x,y))^2-(2-2\cos (\theta(x,y)))$. Let $t:=\theta(x,y)$. We have $g:[0,\pi]\rightarrow \mathbb{R}$ as $g(t)=t^2-2+2\cos t$. Again, we use the second derivative test to conclude that $g(t)\geq 0$ for all $t\in[0,\pi]$. So, we have $\|x-y\|_2\leq \theta(x,y)$.
	\end{proof}
	\par The following lemma establishes the existence of a pointed circular cone enclosing an arbitrary closed convex pointed cone $K \subseteq \mathbb{R}^n$.
	
	\begin{thm} \label{circular_cone_containing_pointed_cone}
		Let $K$ be a closed convex cone in $\mathbb{R}^n$. If $K$ is pointed, then there exists a circular cone $C(u,\phi)$ such that $K\subseteq C(u,\phi)$ with $\phi <\frac{\pi}{2}$.
	\end{thm}
	\begin{proof}
		Since $K$ closed convex and pointed, from Proposition 1.18 of \cite{Barman_2003}, we have $\mbox{int}(K^*)\neq \emptyset$. Take a unit vector $u\in \mbox{int}(K^*)$. As $u\in \mbox{int}(K^*)\cap \mathbb{S}$, we have $\langle u,x \rangle >0$ for all $x\in K$. In other words, we have 
	\begin{equation}\label{fact:acute_angle_u_and_x}
		\theta(u,x) < \frac{\pi}{2} \quad \text{for all } x \in K.
	\end{equation}
		Let $\phi_u=\sup\{\theta (u,x)\  |\ x\in K\cap \mathbb{S}\}$. We claim $\phi_u<\frac{\pi}{2}$. To see this, assume $\phi_u=\frac{\pi}{2}$. Now we have a sequence $(x_n)$ in $K\cap \mathbb{S}$ such that $\displaystyle\lim_{n\rightarrow \infty}\theta(u,x_n)=\frac{\pi}{2}$. Since $K \cap \mathbb{S}$ is compact with respect to the Euclidean metric on $\mathbb{S}$, it follows from Lemma~\ref{equvalance_of_angle_metric_with_Euclidian_metric} that $K \cap \mathbb{S}$ is also compact with respect to the angular distance metric. Consequently, $(x_n)$ admits a convergent subsequence (with respect to the angular distance metric), say $(x_{n_k}) \to x$.
		 As $K\cap \mathbb{S}$ is compact, we have $x\in K\cap \mathbb{S}$. That is, $x \in K \cap \mathbb{S}$ satisfies $\theta(u,x) = \frac{\pi}{2}$, which contradicts~\eqref{fact:acute_angle_u_and_x}.
		  So, we have $\phi_u<\frac{\pi}{2}$ and from the definition of $\phi_u$, it follows that $K\subseteq C(u,\phi_u)$.
		
	\end{proof}

	\begin{lem}\label{two_parts_circular_cone}
		Let $C_1=C(u_1,\phi_1)$ and $C_2=C(u_2,\phi_2)$ be two pointed circular cones  and let $2\psi=\theta(u_1,u_2)$. If $C_1\cap C_2\neq \{0\}$, then 
		\begin{itemize}
			\item [(i)] $\cos \psi >0$.
			\item [(ii)] $\frac{\cos \phi_1+\cos \phi_2}{2\cos \psi}\in (0,1]$.
		\end{itemize}
	\end{lem}
	\begin{proof}
	\textbf{(i)} Let $y\in C_1\cap C_2$. By the definition of circular cone, we have $\theta(y,u_1)\leq \phi_1$ and $\theta(y,u_2)\leq \phi_2$. Now from triangular inequality of angular distance metric in $\mathbb{S}$, we get $\theta(u_1,u_2)\leq \theta(u_1,y)+\theta(y,u_2)\leq\phi_1+\phi_2$. So we get $\psi\leq \frac{\phi_1+\phi_2}{2}$.  Now, taking cosine on both sides gives $\cos \psi \geq \cos \left(\frac{\phi_1+\phi_2}{2}\right)$. As $C_1$ and $C_2$ are pointed circular cones, we have $\phi_1,\phi_2<\frac{\pi}{2}$ and hence $\cos \left(\frac{\phi_1+\phi_2}{2}\right)>0$.\\
		\textbf{(ii)} First observe that, as $C_1$ and $C_2$ are pointed, we have $\cos \phi_1, \cos \phi_2>0$ and from item (i) we have $\cos \psi>0$. Thus $\frac{\cos \phi_1+\cos \phi_2}{2 \cos \psi}>0$. Now, from part (i), we have  $\cos \psi \geq \cos \left(\frac{\phi_1+\phi_2}{2}\right)$. Since cosine function is concave in $[0,\frac{\pi}{2}]$ we get $\cos \left(\frac{\phi_1+\phi_2}{2}\right)\geq \frac{\cos \phi_1+\cos \phi_2}{2}$. So we conclude $\cos \psi \geq \frac{\cos \phi_1+\cos \phi_2}{2}$. Now as  $\cos \psi >0$, we have $ \frac{\cos \phi_1+\cos \phi_2}{2 \cos \psi}\leq 1$.
	\end{proof}
	\begin{thm}\label{intersection_of_cirular_cone_with_different_angle}
		For pointed circular cones $C_1=C(u_1,\phi_1)$ and $C_2=C(u_2,\phi_2)$ with $u_1\neq u_2$, $C_1\cap C_2$ is contained in a circular cone $C(u_0,\theta_0)$ with $\cos (\theta_0)>\dfrac{\cos \phi_1+\cos \phi_2}{2}$.
	\end{thm}
	\begin{proof}
		If $C_1\cap C_2=\{0\}$, choose any circular cone $C(u_0,\theta_0)$ with $\theta_0=0$.
		\par Assume $C_1\cap C_2\neq \{0\}$. By item (i) of Lemma \ref{two_parts_circular_cone}, we have $\cos \psi >0$ where $2\psi=\theta(u_1,u_2)$. Let 
		$$v_1=(\cos \psi, 0, \sin \psi, 0,\dots,0)\  \mbox{and}\ v_2=(\cos \psi, 0, -\sin \psi, 0,\dots,0).$$ Note that $\|v_1\|=\|v_2\|=1$ and $\langle v_1,v_2 \rangle =\langle u_1, u_2 \rangle= \cos (2\psi)$. Now from Lemma \ref{orthogonal_map-existance}, consider an orthogonal map $O:\mathbb{R}^n \rightarrow \mathbb{R}^n$ such that $O(u_1)=v_1$ and $O(u_2)=v_2$. As $O$ is an angle preserving bijection, we have $D_1:=O(C_1)=C(v_1,\phi_1)$, $D_2:=O(C_2)=C(v_2,\phi_2)$ and $D_1\cap D_2\neq \{0\}$. Now, it is enough to find a circular cone $C(v_0,\theta_0)$ containing $D_1\cap D_2$ as $O^{-1}(C(v_0,\theta_0))=C(O^{-1}(v_0),\theta_0)$ contains $C_1\cap C_2$.
		\par Consider the circular cone $D_0=C(v_0,\theta_0)$ where $v_0:=(1,0,\dots,0)$ and $\theta_0=\arccos\left(\frac{\cos \phi_1+\cos \phi_2}{2 \cos \psi}\right)$. Note that by item (ii) of Lemma \ref{two_parts_circular_cone}, $\theta_0$ is well defined. Now, to see $(D_1\cap D_2)\subseteq D_0$, let $y=(y_1,y_2,\dots, y_n)\in (D_1\cap D_2)$. By the definition of circular cones $D_1$ and $D_2$ we have $y_1 \cos \psi +y_3 \sin \psi \geq \|y\|\cos \phi_1$ and $y_1 \cos \psi -y_3 \sin \psi \geq \|y\|\cos \phi_2$. Note that $\cos \psi>0$ by item (i) of Lemma \ref{two_parts_circular_cone}. Now dividing both sides of the inequalities by $\cos \psi$ results $y_1+y_3 \frac{\sin \psi}{\cos \psi}\geq \|y\|\frac{\cos \phi_1}{\cos \psi}$ and $y_1-y_3 \frac{\sin \psi}{\cos \psi}\geq \|y\|\frac{\cos \phi_2}{\cos \psi}$.
		 Now adding these inequalities, we arrive at $2y_1\geq \|y\|\left(\frac{\cos \phi_1+\cos \phi_2}{ \cos \psi}\right)$ and hence  $y_1\geq \|y\|\left(\frac{\cos \phi_1+\cos \phi_2}{ 2\cos \psi}\right)$. This inequality can be rewritten as $\langle y,v_0 \rangle \geq \|y\| \left(\frac{\cos \phi_1+\cos \phi_2}{ 2\cos \psi}\right)$ or in other words, $y\in D_0$.
		\par As $u_1\neq u_2$ we have $2\psi=\theta(u_1,u_2)\neq 0$ and hence $\cos \psi<1$. Since $C_1$ and $C_2$ are pointed, we have $\cos \phi_1, \cos \phi_2>0$ and this results in the inequalities $\cos \phi_1 \cos \psi < \cos\phi_1$ and $\cos\phi_2 \cos \psi <\cos \phi_2$. In other words $\cos \phi_1<\frac{\cos \phi_1}{\cos \psi}$ and $\cos \phi_2<\frac{\cos \phi_2}{\cos \psi}$. Now adding these inequalities results, $\cos \phi_1+ \cos \phi_2 <\frac{\cos \phi_1+\cos \phi_2}{\cos \psi}$ which is $\frac{\cos \phi_1+ \cos \phi_2}{2}<\frac{\cos \phi_1+\cos \phi_2}{2\cos \psi}$. So we have $\cos \theta_0>\frac{\cos \phi_1+ \cos \phi_2}{2}$.
	\end{proof}
	\begin{col}\label{Intersection_of_circular_cones_wth_same_angle}
		The intersection of two distinct pointed circular cones with the same angular radius $\phi$ is contained in another circular cone with angle $\phi_0<\phi$.
	\end{col}
	\begin{proof}
		Let	$C_1=C(u_1,\phi)$ and $C_2=C(u_2,\phi)$ be two pointed circular cones. As $u_1\neq u_2$, by Theorem \ref{intersection_of_cirular_cone_with_different_angle} there exists circular cone $C(u_0,\phi_0)$ such that $(C_1\cap C_2)\subseteq C(u_0,\phi_0)$ with $\cos \phi_0>\frac{\cos \phi +\cos \phi}{2}=\cos \phi$. So we conclude that $\phi_0<\phi$.
	\end{proof}
	\par 
	\begin{defn}\label{Enclosing_angle_definition}
		Let $K \subseteq \mathbb{R}^n$ be a closed convex pointed cone. An angle $\phi \in \left[0,\frac{\pi}{2}\right)$ is said to be an enclosing angle of $K$ if there exists $u \in \mathbb{S}$ such that $K \subseteq C(u,\phi)$. The set of all enclosing angles of $K$ is denoted by 
		$$A(K) := \left\{\phi \in \left[0,\frac{\pi}{2}\right) \;\middle|\; K \subseteq C(u,\phi) \text{ for some } u \in \mathbb{S}\right\}.$$
	\end{defn}
	
	We now show that for any closed convex pointed cone, the set of enclosing angles is non-empty, bounded, and attains its infimum.
	
	\begin{lem}\label{A_K_minimum}
		If $K \subseteq \mathbb{R}^n$ is a closed convex pointed cone, then $A(K)$ is a non-empty bounded subset of $\mathbb{R}$ satisfying $\inf A(K) \in A(K)$.
	\end{lem}
	
	\begin{proof}
		By definition, $A(K)$ is bounded, and by Theorem \ref{circular_cone_containing_pointed_cone}, $A(K)$ is non-empty. Let $\phi := \inf A(K)$. By the characterization of the infimum, there exists a sequence in $A(K)$, say $(\phi_n)$, converging to $\phi$. In particular, $0 \leq \phi \leq \phi_1 < \frac{\pi}{2}$, which ensures that $\phi \in \left[0,\frac{\pi}{2}\right)$.
		
		For each $n \in \mathbb{N}$, there exists $u_n \in \mathbb{S}$ such that $K \subseteq C(u_n,\phi_n)$, or equivalently, $\theta(k,u_n) \leq \phi_n$ for all $k \in K\cap \mathbb{S}$. Since $\mathbb{S}$ is compact with respect to the angular distance metric, the sequence $(u_n)$ admits a convergent subsequence $(u_{n_m})$ with limit $u \in \mathbb{S}$. 
		
		Fix $\epsilon > 0$. Choose $p \in \mathbb{N}$ sufficiently large such that $|\phi_{n_m} - \phi| < \frac{\epsilon}{2}$ and $\theta(u, u_{n_m}) < \frac{\epsilon}{2}$ for all $m \geq p$. Then, for every $k \in K\cap \mathbb{S}$ and any $m \geq p$, the triangle inequality yields
		\begin{align*}
			\theta(k,u) &\leq \theta(k,u_{n_m}) + \theta(u_{n_m},u) \\
			&\leq \phi_{n_m} + \frac{\epsilon}{2} \\
			&\leq \phi + |\phi_{n_m} - \phi| + \frac{\epsilon}{2} < \phi + \epsilon.
		\end{align*}
		Since $\epsilon > 0$ is arbitrary, it follows that $\theta(k,u) \leq \phi$ for all $k \in K\cap \mathbb{S}$. So, we conclude that $K\subseteq C(u,\phi)$ and hence $\phi\in A(K)$.
	\end{proof}
	
	\par  We see that $A(K)$ in non-empty from Theorem \ref{circular_cone_containing_pointed_cone} and from the definition, it is bounded. Let $a(K):=\inf (A(K))$. From Lemma \ref{A_K_minimum}, we conclude that $a(K)\in A(K)$. So, for every pointed cone $K$ in $\mathbb{R}^n$, there exists the smallest enclosing angle $a(K)$. Now, from Corollary \ref{Intersection_of_circular_cones_wth_same_angle}, we conclude that, for every pointed cone $K$ in $\mathbb{R}^n$, there is a unique circular cone with the smallest angle containing $K$. We call this the smallest enclosing angle of $K$, denoted by $a(K)$, and $\cos(a(K))$ is denoted by $c(K)$. The center of this circular cone is denoted by $d(K)$. We summarize this as follows.
	\begin{thm}\label{Theorem_existance_of_uniue_minimum_angle_circular_cones}
		For every closed convex pointed cone $K \subseteq \mathbb{R}^n$, there exists a unique circular cone of minimum angular radius containing $K$, denoted as $\mathfrak{C}(K):= C(d(K), a(K))$.
	\end{thm}
	
	\section{Chebyshev direction and Chebyshev angle}
	The concept of the Chebyshev center admits its most general formulation within the framework of a metric space.
	\begin{defn}\cite[Definition 1.1]{Alimov_2019}\label{Definition_Chebyshev_center_in_a_metric_space}
		For a bounded set $A$ of a metric space $(M,d)$,
		$$r(A):=\inf \left\{ r\geq0 \ |\ A\subseteq B[x,r]\ \mbox{for some}\ x\in M\ \right\},$$
		where $B[x,r]$ is the closed ball with radius $r$ centered at $x$. The point $x_0\in M$ such that $A\subseteq B[x_0,r(A)]$ is called the Chebyshev center of $A$ and $r(A)$ is called the Chebyshev radius of $A$.
	\end{defn}
	While this definition is valid, a general metric space does not guarantee the existence or the uniqueness of a Chebyshev center. Within finite-dimensional Banach spaces, the existence of a Chebyshev center is guaranteed, although its uniqueness is not assured. For example, consider the Banach space $(\mathbb{R}^2,\|\cdot \|_{\infty})$. For $A=\{(x,0)\in \mathbb{R}^2\ |\ x\in[-1,1]\}$, any element of the set $B=\{(0,y)\ |\ y\in [-1,1]\}$ is a Chebyshev center of $A$. Also note that $r(A)=1$. As a  Hilbert space, $H$ is both quasi-uniformly convex and uniformly convex in every direction; any bounded subset $A$ of $H$ has a unique Chebyshev center (see Theorem 4.12 and Theorem 5.5 of \cite{Alimov_2019}).

We now revisit Theorem \ref{Suff_completely_positive1}, which establishes the complete positivity of the matrix $M = AA^T$ for some $A\in M_{n\times m}(\mathbb{R})$ by imposing a geometric condition on the cone generated by the row vectors of $A$, namely \mbox{cone}(A). The condition $\bar{A}(v)\geq \sqrt{\frac{m-1}{m}}e$ for some $v\in \mathbb{S}$ is equivalent to saying that $\mbox{cone}(A)$ contained in a circular cone centered at $v$ with angle at most $\arccos\left(\sqrt{\frac{m-1}{m}}\right)$.Thus, we obtain the optimal unit vector $v$ if $v$ is the central direction of the circular cone of minimum angular radius containing $\operatorname{cone}(A)$, which is a polyhedral cone.
 We pose this question in general. Given a closed convex cone $K$ in $\mathbb{R}^n$, what is the minimal-angular circular cone that contains $K$? Now, comparing this with Definition \ref{Definition_Chebyshev_center_in_a_metric_space}, we may call the direction of the center of this minimal-angular circular cone the Chebyshev direction of $K$ and the minimal angle the Chebyshev angle of $K$. In view of Theorem \ref{Theorem_existance_of_uniue_minimum_angle_circular_cones}, this definition of the Chebyshev direction and Chebyshev angle of $K$ guarantees the existence and uniqueness for any closed convex pointed cone $K$.
\begin{defn}\label{Definition_Chebyshev_direction_of_K}
	For a closed convex pointed cone $K \subseteq \mathbb{R}^n$, the direction determined by $d(K)$ is called the Chebyshev direction of $K$, and the quantity $a(K)$ is termed the Chebyshev angle of $K$.
\end{defn}
In view of the above definition, Theorem \ref{Theorem_existance_of_uniue_minimum_angle_circular_cones} reads as follows.

\begin{thm}\label{Theorem_existance_and-uniqnes_of_Chebyshev_direction_and_angle_for_cone}
	For every closed convex pointed cone $K \subseteq \mathbb{R}^n$, the Chebyshev direction and the Chebyshev angle of $K$ exist and are uniquely determined.
\end{thm}

Motivated by the well-established theory of Chebyshev centers for bounded sets in Hilbert spaces, one might naturally define a Chebyshev direction for a closed convex pointed cone $K \subseteq \mathbb{R}^n$ by utilizing a bounded base $B$ of $K$. In this scenario, the Chebyshev direction of $K$ would correspond to the direction of the Chebyshev center of $B$. However, as the following example demonstrates, this approach introduces an undesirable ambiguity, as the resulting Chebyshev direction is strictly dependent on the choice of the underlying base.

\begin{ex}
	Consider the closed convex pointed cone $\mathbb{R}^3_+$. We have $\mathfrak{C}(\mathbb{R}^3_+)=C(u,\phi)$ where $u=\left(\frac{1}{\sqrt 3},\frac{1}{\sqrt 3},\frac{1}{\sqrt 3}\right)$ and $\phi=\arccos\left(\frac{1}{\sqrt{3}}\right)$. Consequently, by Definition 
	\ref{Definition_Chebyshev_direction_of_K}, the Chebyshev direction of 
	$\mathbb{R}^3_+$ is uniquely determined by the direction of $u$. Let $B_1=\mbox{conv}\left(\{e_1,e_2,e_3\}\right)$ and $B_2=\mbox{conv}\left(\{e_1,e_2,2e_3\}\right)$ be two bounded bases for $\mathbb{R}^3_+$. The Chebyshev center of $B_1$ is $u_1=\left(\frac{1}{3},\frac{1}{3},\frac{1}{3}\right) $ and the Chebyshev center of $B_2$ is $u_2=\left(\frac{5}{18},\frac{5}{18},\frac{8}{9}\right)$. It is 
	worth noting that while $u_1$ aligns with this Chebyshev direction $u$, 
	the vector $u_2$ does not.
\end{ex}
The following theorem provides the theoretical justification for the newly introduced concept of the Chebyshev direction of a closed convex pointed cone $K$.
\begin{thm}\label{Theorem_Chebyshev_center_in_S_and_cone}
	For a closed convex pointed cone $K\subseteq \mathbb{R}^n$, $u=d(K)$ and $\phi=a(K)$ if and only if $u$ is a Chebyshev center and $\phi$ is the Chebyshev radius of $K\cap \mathbb{S}$ where the underlying metric on $\mathbb{S}$ is the angular distance metric.
\end{thm}
\begin{proof}
	Let $u$ be the Chebyshev direction of $K$ and $\phi$ be the Chebyshev angle of $K$. We have $\mathfrak{C}(K)=C(u,\phi)$. So, for all $x\in K$ we have $\theta(u,x)\leq \phi$. This gives $K\cap S\subseteq B[u,\phi]$. Suppose there exists $\psi<\phi$ such that $\theta(v,y)<\psi$ for some $v\in \mathbb{S}$ and for all $y\in K\cap \mathbb{S}$, we have $K\subseteq C(v,\psi)$ which is a contradiction to Theorem \ref{Theorem_existance_of_uniue_minimum_angle_circular_cones}. So, $\phi$ must be the Chebyshev radius of $K\cap \mathbb{S}$ with angular distance metric. Also, we have $K\cap S\subseteq B[u,\phi]$. So, we conclude that $u$ is a Chebyshev center of $K\cap \mathbb{S}$.
	\par  Now, let $u$ be a Chebyshev center of $K \cap \mathbb{S}$ with Chebyshev radius $\phi$. As $K\cap S\subseteq B[u,\phi]$, we have $K\subseteq C(u,\phi)$. Suppose, $K\subseteq C(w,\psi)$ for some $\psi< \phi$ and $w\in \mathbb{S}$, then $K\cap S\subseteq B[w,\psi]$ which is  a contradiction for $\phi$ being the Chebyshev radius of $K\cap \mathbb{S}$. Furthermore, suppose there exists $w \in \mathbb{S}$ with $w \neq u$ such that $K \subseteq C(w,\phi)$. By Corollary~\ref{Intersection_of_circular_cones_wth_same_angle}, there exist $w_0 \in \mathbb{S}$ and $\phi_0 < \phi$ such that $K \subseteq C(w_0,\phi_0)$, which is impossible by the preceding argument. Consequently, the inclusion $K \subseteq C(u,\phi)$ is minimal, and we conclude that $d(K) = u$ and $a(K) = \phi$.
\end{proof}
\par It is worth noting that if we equip $\mathbb{S}\subseteq \mathbb{R}^n$ with the angular distance metric, the Chebyshev center of a closed and bounded subset $A \subseteq \mathbb{S}$ is not necessarily unique. To illustrate this, consider the subset $A = \{e_1, -e_1\}$ of $\mathbb{S}$. The Chebyshev radius of $A$ is given by $\frac{\pi}{2}$ radians, and any point in the set $B=\{e_2,e_3,\dots e_n,-e_2,-e_3,\dots,-e_n\}$ serve as valid Chebyshev centers of $A$.
\par For a subset $P \subseteq \mathbb{S}$, a pair of vectors $(x,y) \in P \times P$ is called an antipodal pair if $\theta(x,y) = \pi$. We say that $P$ is geodesically convex if, for all $x,y \in P$, the unique shortest geodesic segment joining $x$ and $y$ is entirely contained in $P$. In light of the preceding results, the existence and uniqueness of the Chebyshev center are guaranteed for certain subsets of $\mathbb{S}$, as stated in the following theorem.

\begin{thm}\label{Theorem_existence_and_uniqueness_of_Chebyshev_center_in_S}
	Let $\mathbb{S}$ be endowed with the angular distance metric. If $P \subseteq \mathbb{S}$ is a non-empty, closed, geodesically convex subset containing no antipodal pairs, then $P$ admits a unique Chebyshev center.
\end{thm}

\begin{proof}
	Since $P$ is closed, geodesically convex, and free of antipodal pairs, $\operatorname{cone}(P)$ is a closed, convex, pointed cone. Consequently, the existence and uniqueness of the Chebyshev center of $P$ follow directly from Theorems~\ref{Theorem_existance_and-uniqnes_of_Chebyshev_direction_and_angle_for_cone} and~\ref{Theorem_Chebyshev_center_in_S_and_cone}.
\end{proof}
	
It shall be noted that, the angular distance metric is not induced by an inner product and hence the existence and uniqueness of the Chebyshev center of $P$ cannot be deduced from standard Hilbert space arguments.

\section{How to find the Chebyshev direction?}
	\par We now pose the following question: given a closed convex pointed cone $K \subseteq \mathbb{R}^n$, how can we find $\mathfrak{C}(K)$? To answer this, we utilize the function $f:\mathbb{S}\to \mathbb{R}$ given by $f(x)=\displaystyle\min_{y\in G(K)}\langle x, y\rangle$.
	
	\begin{lem}\label{max_min}
		For a closed convex pointed cone  $K \subseteq \mathbb{R}^n$, let 
		$$\displaystyle c_K := \max_{x\in\mathbb{S}} \min_{y\in G(K)} \langle x, y \rangle.$$
		 Then there exists a unique vector $d_K\in \mathbb{S}$ such that $f(d_K)=c_K$. Moreover, $d(K) = d_K$ and $c(K) = c_K$.
	\end{lem}
	\begin{proof}
		We see that $f(x)$ is a continuous function. As $\mathbb{S}$ is compact, there exists $u_K\in \mathbb{S}$ such that $f(u_K)=\displaystyle \max_{x\in \mathbb{S}} f(x)$. So $c_K$ is well-defined. Now we observe that, for all $u\in \mathbb{S}$, we have $K\subseteq C(u,\arccos(f(u)))$. To see this, consider $v\in G(K)$. We have $\langle v,u \rangle\geq f(u)=\|v\|f(u)$. So, we get $v\in C(u,\arccos(f(u)))$ and hence $K\subseteq C(u,\arccos(f(u)))$. As maximizing $f(x)$ over $\mathbb{S}$ is equivalent to minimizing $\arccos(f(x))$ over $\mathbb{S}$, we conclude that the circular cone with minimum angular radius containing $K$ must be $C(d_K,a_K)$ where $a_K=\arccos (c_K)$. So, we have $\mathfrak{C}(K)=C(d_K,a_K)$ and from Theorem \ref{Theorem_existance_of_uniue_minimum_angle_circular_cones} it follows that $d_K$ is unique and $c(K)=c_K$.
	\end{proof}
	In the above lemma, we formulated the problem of finding $\mathfrak{C}(K)$ for a given closed convex pointed cone $K$ in $\mathbb{R}^n$ as a max-min problem. Now we investigate the problem for a pointed polyhedral cone $K$.
\begin{thm}\label{Solving_maximin_for_polyhydral_cone}
For a pointed polyhedral cone $K$ in $\mathbb{R}^n$ with $G(K)=\{u_1,u_2,\dots,u_k\}$, the problem $\displaystyle\max_{x\in \mathbb{S}} \min_{y\in  G(K) }\langle x, y\rangle$ is equivalent to solving the following problem
\begin{equation*}
	\begin{aligned}
		& \min_{\lambda \in \mathbb{R}^k} & & \left\|\sum_{i=1}^k\lambda_iu_i\right\| \\
		& \text{s.t} & & \sum_{i=1}^k\lambda_i=1\\
		& & & \lambda_i\geq 0 , \quad \mbox{for all}\ i\in \langle k \rangle
	\end{aligned}
\end{equation*}
\end{thm}
\begin{proof}
Consider $\displaystyle\max_{x\in \mathbb{S}} \min_{y\in  G(K) }\langle x, y\rangle$ which is same as $\displaystyle\max_{x\in \mathbb{S}} \min_{i\in  \langle k \rangle }\langle x, u_i\rangle$. Let $t:=\displaystyle \min_{i\in  \langle k \rangle }\langle x, u_i\rangle$ equivalently $t-\langle x,u_i \rangle \leq 0$ for all $i\in \langle k \rangle$. Also note that $x\in \mathbb{S}$ if and only if $\|x\|^2-1=0$. Thus, we reformulate the problem as
\begin{equation*}
	\begin{aligned}
		& \max & & t \\
		& \text{s.t.} & & t-\langle x,u_i \rangle \leq 0 \quad \text{for all } i\in \langle k \rangle, \\
		& & & \|x\|^2-1=0.
	\end{aligned}
\end{equation*}
Equivalently, we consider the minimization problem
\begin{equation}\label{KKT_reformulation}
	\begin{aligned}
		& \min & & -t \\
		& \text{s.t.} & & t-\langle x,u_i \rangle \leq 0 \quad \text{for all } i\in \langle k \rangle, \\
		& & & \|x\|^2-1=0.
	\end{aligned}
\end{equation}
Notice that the Mangasarian-Fromovitz constraint qualification (MFCQ) holds at every feasible point $(x,t)$ of \eqref{KKT_reformulation}. Consequently, we can apply the Karush-Kuhn-Tucker (KKT) conditions to \eqref{KKT_reformulation}.
\par The Lagrangian function for the above problem is
\begin{equation}\label{Equation_legrangian}
	L(t,x,\lambda,\mu)=-t+\sum_{i=1}^k \lambda_i \left(t-\langle x,u_i \rangle \right)+\mu \left(\|x\|^2-1\right)
\end{equation}
where $x=(x_1,x_2,\dots,x_n)$, $\lambda=(\lambda_1,\lambda_2,\dots, \lambda_k)$ with $\lambda_i \geq 0$ for all $i\in \langle k \rangle$ and $\mu \in \mathbb{R}$. 


Now, $\nabla L=0$ implies
$$\sum_{i=1}^k\lambda_i=1\ \mbox{and}\ 2\mu x=\sum_{i=1}^k \lambda_i u_i.$$
As $K$ is pointed and $\lambda_i\geq 0$ for all $i\in \langle k \rangle$, we have $\mu \neq 0$. So we get $x=\dfrac{1}{2\mu}\displaystyle \sum_{i=1}^k \lambda_i u_i$. To simplify the notations, we use $x=\dfrac{w}{2\mu}$ where $w:=\displaystyle \sum_{i=1}^k \lambda_i u_i$. Now, substituting $x$ in equation (\ref{Equation_legrangian}) results
$$L(t,x,\lambda,\mu)=-t+\sum_{i=1}^k \lambda_i t-\sum_{i=1}^k \frac{\lambda_i}{2\mu}\langle w,u_i\rangle +\frac{\mu}{4\mu^2}\|w\|^2-\mu.$$
As $\displaystyle \sum_{i=1}^k\lambda_i=1$, the above equation reduces to
\begin{align*}
	L(t,x,\lambda,\mu)&=-\frac{1}{2\mu}\left\langle w, \sum_{i=1}^k \lambda_i u_i \right\rangle+\frac{1}{4\mu}\|w\|^2-\mu\\
	&=-\frac{1}{2\mu}\langle w,w \rangle +\frac{1}{4\mu}\|w\|^2-\mu=-\frac{1}{2\mu}\|w\|^2+\frac{1}{4\mu}\|w\|^2-\mu\\
	&=-\frac{\|w\|^2}{4\mu}-\mu.
\end{align*}
Therefore, the Lagrangian dual problem is
\begin{equation}\label{Equation_legrangian_dual}
	\begin{aligned}
		& \max & & g(t,x,\lambda,\mu)= -\frac{\|w\|^2}{4\mu}-\mu\\
		& \text{s.t} & &\lambda_i \geq 0\quad \mbox{for all}\ i\in \langle k \rangle\\
		& & &\sum_{i=1}^k \lambda_i=1\\
		& & & \mu\neq 0.
	\end{aligned}
\end{equation}
On equating $\frac{\partial g}{\partial \mu}$ to $0$ gives $\|w\|^2=4\mu^2$ equivalently $2\mu=\|w\|$. So, we have
$$g(t,x,\lambda,\mu)=-\frac{\|w\|^2}{2\|w\|}-\frac{\|w\|}{2}=-\frac{\|w\|}{2}-\frac{\|w\|}{2}=-\|w\|.$$
As maximizing $(-\|w\|)$ is same as minimizing $\|w\|$, problem (\ref{Equation_legrangian_dual}) reduces to 
\begin{equation*}
	\begin{aligned}
		& \min_{\lambda \in \mathbb{R}^k} & & \|w\|=\left\|\sum_{i=1}^k\lambda_iu_i\right\| \\
		& \text{s.t} & & \sum_{i=1}^k\lambda_i=1\\
		& & & \lambda_i\geq 0 , \quad \mbox{for all}\ i\in \langle k \rangle
	\end{aligned}
\end{equation*}
\end{proof}
\section{Measure of pointedness of a polyhedral cone}
\par In this section, we establish a connection between $c(K)$ and the measure of pointedness for a polyhedral cone $K \subseteq \mathbb{R}^n$. To this end, we first present a preparatory lemma establishing that the minimal norms of two specific sets associated with $K$ are equal.

\begin{lem}\label{inf_A=inf_B}
	For $G\subseteq \mathbb{S}$, let $K=\operatorname{cone}(G)$, $A=\operatorname{conv}(G)$ and $B=\operatorname{conv}(K\cap \mathbb{S})$. We have $\displaystyle\inf_{x\in A}\|x\|=\inf_{x\in B}\|x\|$.
\end{lem} 
\begin{proof}
	Given $x\in K\cap\mathbb{S}$, we have $x=\displaystyle\sum_{i=1}^p \beta_i g_i$ for some $g_i\in G$ and $\beta_i\geq 0$ for all $i\in \langle p \rangle$. As $x\neq 0$, we have $\beta:=\displaystyle\sum_{i=1}^p \beta_i>0$. Writing $x'=\frac{1}{\beta} x\in A$, we have $\|x'\|\leq 1$ and $1=\|x\|=\beta \|x'\|\leq \beta$. Hence, 
	\begin{equation*}\label{equation_x_and_x'}
		\forall\  x\in K\cap\mathbb{S},\ \exists x'\in A\ \mbox{such that}\ x=\beta x' \mbox{with}\ \beta\geq 1.
	\end{equation*}
	Now, for $x,y\in K\cap \mathbb{S}$, let $x=\beta x'$ and $y=\gamma y'$ such that $x',y'\in A$ with $\beta,\gamma\geq 1$. Thus we have
	\begin{equation*}\label{equation_inner_product_x'y'}
		\langle x,y \rangle =\langle \beta x, \gamma y \rangle=\beta \gamma \langle x',y' \rangle\geq \langle x',y' \rangle.
	\end{equation*}
	Let $z\in B$. Then $z=\displaystyle\sum_{i=1}^k \alpha_i v_i$ for some $v_i\in K\cap \mathbb{S}$ and $\alpha_i\geq 0$ for all $i\in \langle k \rangle$ with $\displaystyle\sum_{i=1}^k \alpha_i=1$. Consider $z_0=\displaystyle\sum_{i=1}^k \alpha_i v_i'$. As $v_i'\in A$ for all $i\in\langle k \rangle$, we have $z_0\in A$. Thus
	$$\|z_0\|^2=\left\langle \sum_{i=1}^k \alpha_i v_i',\sum_{i=1}^k \alpha_i v_i' \right\rangle =\sum_{i,j\in\langle k \rangle} \alpha_i \alpha_j \langle v_i',v_j' \rangle \leq \sum_{i,j\in\langle k \rangle} \alpha_i \alpha_j \langle v_i,v_j \rangle =\|z\|^2.$$
	So, for all $z\in B$, there exists $z_0\in A$ such that $\|z_0\|\leq \|z\|$. This along with $A\subseteq B$, we have $\displaystyle\inf_{x\in A}\|x\|=\inf_{x\in B}\|x\|$.
\end{proof}
\par In \cite{Seeger_2005}, Iusem and Seeger discuss the problem of measuring the pointedness of a closed convex cone $K$ in a Hilbert space, and they provide three functions as indices to measure pointedness of a cone. The first index of pointedness from~\cite{Seeger_2005} is defined as follows:

For a closed convex cone $K$ in $\mathbb{R}^n$, let
$$
f_{\star}(K) := \operatorname{dist}\bigl(0, \operatorname{conv}(K \cap \mathbb{S})\bigr).
$$

where $\mbox{dist}[0,A]$ is the distance between $0$ and, $A\subseteq \mathbb{R}^n$. We observe that $f_{\star}(K)=1$ if and only if $K$ is a ray and $f_{\star}(K)=0$ if and only if $K$ is not pointed.   Now, in case of cone $K$ with $G(K)=\{u_1,u_2,\dots,u_k\}$, using Lemma \ref{inf_A=inf_B} and Theorem \ref{Solving_maximin_for_polyhydral_cone}, we conclude that $f_{\star}(K)=c(K)$.
\section{Chebyshev direction and complete positivity}
In this section, we give a sufficient condition for a doubly nonnegative matrix $M$ to be completely positive in terms of the minimum enclosing angle of a polyhedral cone associated with $M$. This condition builds upon our previous work \cite{Manu_2027}. To provide necessary context, we first introduce the essential prerequisites established in \cite{Manu_2027} and then present the main result. 
\par We say $v\geq 0$ for a vector $v\in \mathbb{R}^n$ if $v$ is entry-wise non-negative and $u\geq v$ if $u-v\geq 0$. Consider a matrix $M\in M_{n\times m}(\mathbb{R})$. For $i\in \langle n \rangle, j\in \langle m \rangle$, we denote the $i$-th row  and $j$-th column of $M$ by $r_i(M)$ and $c_j(M)$ respectively. The $ij$-th entry of $M$ is denoted by $M_{ij}$. $\displaystyle\bar{M}$ denotes the $n\times m$ matrix with normalized row vectors of $M$. That is $r_i(\bar{M}):=\bar{r_i}$ where $r_i=r_i(M)$. We say $M\geq 0$ if $M_{ij}\geq 0$ for all $i\in \langle n \rangle, j\in \langle j \rangle$. The polyhedral cone in $\mathbb{R}^m$ generated by $n$-row vectors of $M$ is denoted by $\mbox{cone}(M)$. Note that $\mbox{cone}(M)=\mbox{cone}(\bar{M})$ and $G(\mbox{cone}(M))=\left\{r_i(\bar{M})\ | i\in \langle n \rangle\right\}$. Throughout this section, whenever we write $M = AA^T$, we assume as in~\cite{Manu_2027} that $M_{ii} \neq 0$ (equivalently, $r_i(A) \neq 0$) for all $i \in \langle n \rangle$. Note also that the sufficient conditions established in~\cite{Manu_2027} are non-trivial only for $n \geq 5$, since every doubly nonnegative matrix of order $n \leq 4$ is known to be completely positive.

\par To avoid redundant exposition, we assume the reader is familiar with the cones of completely positive and positive semidefinite matrices within the inner product space of $n \times n$ real symmetric matrices. Consequently, we omit a detailed repetition of the foundational material covered in \cite{Manu_2027}. 
\par Although Theorem~\ref{Suff_completely_positive1} provides a useful sufficient condition for a positive semidefinite matrix $M$ to be completely positive, verifying it requires searching over the entire unit sphere $\mathbb{S}$ for a vector $v$ satisfying $\bar{A}(v) \geq \sqrt{\frac{m-1}{m}}$. The following theorem overcomes this difficulty by reducing the verification to a single vector in $\mathbb{S}$, namely the Chebyshev direction of the polyhedral cone generated by the rows of $A$ in $\mathbb{R}^m$.
\begin{thm}\label{Thm_reducing_S_to_Chebyshev_direction}
	Let $M \in M_n(\mathbb{R})$ with $M = AA^T$ for some $A \in M_{n \times m}(\mathbb{R})$. There exists a unit vector $v \in \mathbb{R}^m$ such that $\bar{A}(v) \geq \sqrt{\frac{m-1}{m}}e$ if and only if $\bar{A}(u) \geq \sqrt{\frac{m-1}{m}}e$, where $u := d(\operatorname{cone}(A))$.
\end{thm}
\begin{proof}
	Let $K := \operatorname{cone}(A)$. The sufficiency follows immediately by taking $v = u$, since $u \in \mathbb{S}$. 
	
	For the necessity, suppose that there exists a unit vector $v \in \mathbb{R}^m$ satisfying $\bar{A}(v) \geq \sqrt{\frac{m-1}{m}}e$. Equivalently,
	\[
	\langle r_i(\bar{A}), v \rangle \geq \sqrt{\frac{m-1}{m}} \quad \text{for all } i \in \langle n \rangle,
	\]
	which means that $\theta\bigl(r_i(\bar{A}), v\bigr) \leq \phi$ for all $i \in \langle n \rangle$, where $\phi := \arccos\left(\sqrt{\frac{m-1}{m}}\right)$. Consequently, $K \subseteq C(v, \phi)$. Note that since $\sqrt{\frac{m-1}{m}} > 0$ (for $m \geq 2$), $C(v, \phi)$ is a pointed circular cone, and hence $K$ is a closed, convex, pointed cone. By the definition of $\mathfrak{C}(K) = C(d(K), a(K))$, it follows that $K \subseteq \mathfrak{C}(K)$ and $a(K) \leq \phi$. Therefore,
	\[
	\theta\bigl(d(K), r_i(\bar{A})\bigr) \leq a(K) \leq \phi \quad \text{for all } i \in \langle n \rangle.
	\]
	Taking cosines yields $\langle r_i(\bar{A}), d(K) \rangle \geq \sqrt{\frac{m-1}{m}}$ for all $i \in \langle n \rangle$, and thus $\bar{A}(u) \geq \sqrt{\frac{m-1}{m}}e$.
\end{proof}
As a direct consequence, we obtain the following corollary, which improves upon Theorem~\ref{Suff_completely_positive1}.
\begin{col}
	Let $M \in M_n(\mathbb{R})$ be a positive semidefinite matrix with $M = AA^T$ for some $A \in M_{n \times m}(\mathbb{R})$. If $c(\operatorname{cone}(A)) \geq \sqrt{\frac{m-1}{m}}$, then $M$ is completely positive.
\end{col}
\begin{proof}
	Let $K := \operatorname{cone}(A)$ and $u := d(K)$.  As $c(\operatorname{cone}(A))\geq \sqrt{\frac{m-1}{m}}$, we have $a(K)\leq \phi$ where $\phi := \arccos\left(\sqrt{\frac{m-1}{m}}\right)$. we have $K\subseteq \mathfrak{C}(K)=C(u,\phi)$. This means $\theta\left(r_i(\bar{A}),u\right)\leq \phi$ for all $n\in \langle n \rangle$. So we have
	$$
	\langle r_i(\bar{A}), u \rangle \geq \sqrt{\frac{m-1}{m}} \quad \text{for all } i \in \langle n \rangle,
	$$
	or equivalently, $\bar{A}(u) \geq \sqrt{\frac{m-1}{m}}e$. The result now follows directly from Theorems~\ref{Thm_reducing_S_to_Chebyshev_direction} and~\ref{Suff_completely_positive1}.
\end{proof}

\section{Examples}
A pointed polyhedral cone $K$ in $\mathbb{R}^n$ is called an equiangular cone with angle $\alpha \in (0,\pi)$ if $G(K)=\{u_1,u_2,\dots,u_k\}$ with $\theta(u_i,u_j)=\alpha$. We note that $\mathbb{R}^n_+$ is an equiangular cone with $\alpha=\frac{\pi}{2}$.
\begin{ex}
	For an equiangular cone $K$ in $\mathbb{R}^n$ with $G(K)=\{u_1,u_2,\dots,u_k\}$, we have $d(K)=\bar{u}$ where $u=\displaystyle\sum_{i=1}^k u_i$ and $c(K)=\sqrt{\beta+\dfrac{1-\beta}{k}}$ where $\beta=\cos \alpha$.
\end{ex}
\begin{proof}
	We have $\langle u_i, u_j \rangle=\beta$ for all $i\neq j \in \langle k \rangle$ and $\langle u_i,u_i \rangle=1$ for all $i\in \langle k \rangle$. By Lemma \ref{max_min}, $d(K)=\arg \left(\displaystyle\max_{x\in \mathbb{S}} \min_{i\in  \langle k \rangle }\langle x, u_i\rangle\right)$. Now using Theorem \ref{Solving_maximin_for_polyhydral_cone} to find $d(K)$ and $c(K)$. For $\lambda_i\geq 0$ for all $i\in \langle k \rangle$ with $\sum_{i=1}^k \lambda_i=1$, we have
	\begin{align*}
		\left\| \sum_{i=1}^k \lambda_iu_i\right\|^2&=\sum_{i,i\in \langle k \rangle} \lambda_i \lambda_j \langle u_i,u_j \rangle =\sum_{i=1}^k \lambda_i^2 \langle u_i, u_i \rangle +\sum_{i\neq j\in\langle k \rangle} \lambda_i\lambda_j \langle u_i,u_j \rangle\\
		&=\sum_{i=1}^k \lambda_i^2+\sum_{i\neq j\in\langle k \rangle} \lambda_i \lambda_j \beta.
	\end{align*}
On further simplification, we get
\begin{align*}
\sum_{i\neq j\in\langle k \rangle} \lambda_i \lambda_j \beta&=\beta \left(\sum_{i=1}^k \lambda_i \left(\sum_{j\neq i} \lambda_j\right)\right)=\beta \left(\sum_{i=1}^k \lambda_i(1-\lambda_i)\right)\\
&=\beta \left(\sum_{i=1}^k \lambda_i-\sum_{i=1}^k \lambda_i^2\right)=\beta \left(1-\sum_{i=1}^k \lambda_i^2\right).
\end{align*}
Now,
$$\left\| \sum_{i=1}^k \lambda_iu_i\right\|^2=\sum_{i=1}^k \lambda_i^2+\beta \left(1-\sum_{i=1}^k \lambda_i^2\right)=(1-\beta)\sum_{i=1}^k \lambda_i^2+\beta. $$
So, minimizing $\left\| \sum_{i=1}^k \lambda_iu_i\right\|$ is same as minimizing $\sqrt{(1-\beta)\sum_{i=1}^k \lambda_i^2+\beta}$ and this minimum is achieved only when $\sum_{i=1}^k \lambda_i^2$ is minimum. Hence, the solution is $\lambda_i=\frac{1}{k}$ for all $i\in \langle k \rangle$. So, $d(K)$ is the unit vector in the direction of $\frac{1}{k}\sum_{i=1}^k u_i$. Thus we have
$$c(K)=\sqrt{(1-\beta)\sum_{i=1}^k \left(\frac{1}{k}\right)^2+\beta}=\sqrt{\beta+\frac{1-\beta}{k}}. $$
\end{proof}
In view of the above example, we observe that $c(\mathbb{R}^n_+)=\sqrt{\frac{1}{n}}$ and $u(\mathbb{R}^n_+)$ is the unit vector in the direction of the all-ones vector.
\par For a polyhedral cone $K$ in $\mathbb{R}^n$ with $G(K)=\{u_1,u_2,\dots,u_k\}$, one might naturally expect that $d(K)=\bar{u}$ for $u=u_1+u_2+\dots+u_k$ or $u=u_l+u_m$ where $\theta(u_l,u_m)=\max \{\theta(u_i,u_j)\ |\ i,j\in \langle k \rangle\}$. The following counterexample shows that this is not the case.
\begin{ex}
	For the polyhedral cone $K$ in $\mathbb{R}^3$ generated by the vectors $(1,0,0)$, $(0,1,0)$, and $(2,3,6)$, we have $d(K)=\left(\displaystyle\frac{3}{\sqrt{19}}, \frac{3}{\sqrt{19}}, \frac{1}{\sqrt{19}}\right) $ and $c(K)=\displaystyle\frac{3}{\sqrt{19}}$.
\end{ex}
\begin{proof}
	We take $G(K)=\left\{ u_1,u_2,u_3\right\}$ for $ u_1=(1,0,0), u_2=(0,1,0),$ and $u_3=\left(\displaystyle\frac{2}{7},\frac{3}{7},\frac{6}{7}\right)$. First observe that $\theta(u_1,u_2)=\displaystyle\frac{\pi}{2}$ is the maximum among $\theta(u_i,u_j)$ for $i,j\in \langle 3 \rangle$ and $d(K)$ is not in the direction of $u_1+u_2+u_3$ or $u_1+u_2$. To get $d(K)$ and $c(K)$, in view of Theorem \ref{Solving_maximin_for_polyhydral_cone}, we have to solve the following optimization problem for $w:=(x,y,z)$.
	\begin{equation*}
		\begin{aligned}
			& \min_{w \in \mathbb{R}^3} & & f(w)=\left\|\left(x+\frac{2z}{7},y+\frac{3z}{7},\frac{6z}{7}\right)\right\| \\
			& \text{s.t} & & x+y+z=1\\
			& & & x,y,z\geq 0.
		\end{aligned}
	\end{equation*}
We have $(f(w))^2=x^2 + y^2 + z^2 + \frac{4}{7}xz + \frac{6}{7}yz$. As the objective function $f(w)$ and $(f(w))^2$ have the same set of minimizers, the problem of minimizing the quadratic form $(f(w))^2$ can be achieved using Lagrange multipliers method. On solving, we have the optimal solution at $u=\left(\displaystyle\frac{8}{19}, \frac{15}{38},\frac{7}{38}\right)$ and hence we have $d(K)=\bar{v}$ for $v=\left(\displaystyle\frac{9}{19},\frac{9}{19},\frac{3}{19}\right)$. So we have $c(K)=f(v)=\displaystyle\frac{3}{\sqrt{19}}$ and $d(K)=\left(\displaystyle\frac{3}{\sqrt{19}}, \frac{3}{\sqrt{19}}, \frac{1}{\sqrt{19}}\right)$.
\end{proof}

\section*{Acknowledgment}
The first author thanks Council of Scientific and Industrial Research, India for financial support as a Senior Research Fellow. (09/1327(15449)/2022-EMR-I).

\section*{Declarations}

\begin{itemize}
\item \textbf{Data availability} Not applicable.
\item \textbf{Conflict of interest} The authors have no conflicts of interest to declare that are relevant to the content of
this paper.
\end{itemize}

\bibliographystyle{plain}
\bibliography{ref}
\end{document}